\documentclass[11pt]{amsart}
\usepackage[margin=1.1in]{geometry}
\usepackage{amsmath,amssymb,amsthm}

\theoremstyle{plain}
\newtheorem{theorem}{Theorem}
\newtheorem{lemma}{Lemma}

\theoremstyle{remark}
\newtheorem*{remark}{Remark}

\renewcommand{\Pr}{\mathbb{P}}
\DeclareMathOperator{\poly}{poly}

\title{Karger's algorithm applied to cycles}
\author{Jim Geelen}
\address{University of Waterloo, Canada}
\date{\today}

\begin{document}
\maketitle

\begin{abstract}
We prove that the first cycle encountered in a random ordering of the edges of an $n$-vertex graph $G$, is a shortest cycle of $G$  
with probability at least $\frac1{2\, n^8}.$ This is analogous to Karger's results on minimum cuts.
The result is implicitly contained in a recent paper of Chandrasekaran, Chekuri, and Zhu.
\end{abstract}

\section{Introduction}
The results presented here are essentially due to 
Chandrasekaran, Chekuri, and Zhu~\cite{CCZ}, although the statement and proofs are simpler.

One way to state Karger's randomized min-cut algorithm is to 
mark the edges of a graph, one at a time, according to a randomly generated order,
and to return the first cut that is contained within the marked edges. The more typical statement is to 
contract the edges, one at a time, in reverse order until a single cut remains; these two versions
of the algorithm return the same cut.
Karger~\cite{Karger} proved the following result.
\begin{theorem}[Karger's Theorem]
Let $C^*$ be a minimum cut in an $n$-vertex connected graph $G=(V,E)$.
If $C'$ is the first cut encountered in a random ordering of the edges of $G$, then $C'=C^*$ 
with probability at least $\frac{2}{n(n-1)}$.
\end{theorem}
A single random ordering finds a minimum cut with probability at least
$1/\poly(n)$. Taking the best cut from  $c\cdot\poly(n)$ random orderings  succeeds with  probability  $1-e^{-c}$. 

The main result of this paper is the following. 
\begin{theorem}\label{new}
Let $C$ be a shortest cycle in a simple, $n$-vertex graph $G=(V,E)$.
If $C'$ is the first cycle encountered in a random ordering of the edges of $G$, then $C'=C$ 
with probability at least $\frac1{2\, n^8}.$
\end{theorem}
The bound in Karger's Theorem is tight for cycles, but
we suspect that the bound in Theorem~\ref{new} can be improved to $\frac c{n^4}$.
Having a lower-bound of the form $\frac{1}{\poly(n)}$  implies that there 
are at most $\poly(n)$ distinct shortest cycles. 
Subramanian~\cite{Subramanian} proved that the number of shortest cycles in
$n$-vertex graph is $O(n^4)$ and 
complete bipartite graphs preclude stronger bounds. 

\section{Random subgraphs}

For a graph $G=(V,E)$ and $p\in [0,1]$, a {\em $p$-random subgraph}
of $G$ is a subgraph $H$, with vertex set $V$, where each edge is chosen 
independently with probability $p$.
Chandrasekaran, Chekuri, and Zhu~\cite{CCZ} show that, for an appropriate 
choice of $p$, a $p$-random subgraph $H$ of  $G$ contains a prescribed shortest cycle
and no other cycle. We reprove that result in this section. For a path or cycle $P$ we abbreviate $|E(P)|$ to $|P|$.
\begin{lemma}\label{long paths}
Let $C$ be a shortest cycle in a graph $H$ and let $r$ be a positive integer with $|C|\ge 2r+1$.
If $H\setminus E(C)$ has no path of length $r+1$, then $C$ is the only cycle in $H$.
\end{lemma}

\begin{proof} We prove the contrapositive;
suppose that $H$ contains a cycle $C'$ other than $C$.
Note that $|C'|\ge r+2$, so we may assume that $E(C)\cap E(C')\neq\emptyset$.
Let $P$ be a component of $C'\setminus E(C)$ with at least one edge. Note that $P$
is a path and its ends, say $u$ and $v$, are in $C$. 
Consider the two $(u,v)$-paths $P_1$ and $P_2$ in $C$.
Since $P\cup P_1$ and $P\cup P_2$ each contain a cycle, we have $|P\cup P_1|+|P\cup P_2|\ge 2|C|$.
Hence $2|P|\ge |C|\ge 2r+1$, so $|P|>r$, as required.
\end{proof}

\begin{lemma}\label{no long path}
For a positive integer $r$, let $G$ be an $n$-vertex graph with girth at least 
$2r+1$. For  $p=\left(\frac 1{n^2}\right)^{\frac 1 r}$, the probability that
 a $p$-random subgraph $H$ of $G$ contains a path of length $r$ 
is at most $\frac 1 2$.
\end{lemma}

\begin{proof}
Let $\mathcal P$ be the set of all paths of length $r$ in $G$.
Since $G$ has girth at least $2r+1$,  each path in $\mathcal P$ is the unique shortest path between its ends and, hence,
$|\mathcal P|\le {n\choose 2} \le \frac{n^2}{2}$. By the union bound, the probability that $H$ contains at least one of the paths in $\mathcal P$ is at most
$ |\mathcal P|p^r \le \frac{n^2}{2}\left(\frac1{n^{2}}\right)  = \frac 1 2.$
\end{proof}

\begin{theorem}\label{main}
Let $C$ be a shortest cycle in a simple $n$-vertex graph $G$, let 
$r$ be a positive integer with $2r+1\le |C|\le 2r+2$, and let $p=\left(\frac 1{n^2}\right)^{\frac 1 r}$.
With probability at least $\frac1{2\,n^8}$, a $p$-random subgraph $H$ of $G$ contains
$C$ and no other cycle of $G$.
\end{theorem}

\begin{proof}
Let $g=|C|$. Note that $g\le 4r$.
The following two events are independent as they condition on disjoint edge-sets:
\begin{itemize}
\item[\bf E1:] \quad $H$ contains $C$.
\item[\bf E2:] \quad there is no path of length $r$ in $H\setminus E(C)$.
\end{itemize}
Note that $H\setminus E(C)$ is a $p$-random subgraph of $G\setminus E(C)$, so,
by Lemma~\ref{no long path}, $\Pr[ \mbox{E2}]\ge \frac 1 2$. Then
$$ \Pr[ \mbox{E1 and E2}] = 
 \Pr[ \mbox{E1}]\cdot \Pr[ \mbox{E2}] \ge p^g\, \frac 1 2 \ge \left(\frac 1{n^2}\right)^{4} \frac 1 2 = \frac1{2\,n^8}.
 $$
Now the result follows from Lemma~\ref{long paths}.
 \end{proof}

\begin{remark}
The bound in Theorem~\ref{main} improves to $\frac1{2\,n^{4(1+\frac 1 r)}}$ when we $g\le 2r+2$ instead of $g\le 4r$.
\end{remark}

\section{Random orderings}

It remains to explain the connection between Theorems~\ref{main} and~\ref{new}.

Let  $C$ be a shortest cycle in a graph $G$ and let $p\in[0,1]$.
We construct a uniformly random ordering of $E$ by sorting the edges according to
weights in $[0,1]$ that we assign uniformly and independently at random.
Now let $H$ be the subgraph containing $V$ and all edges of weight at most $p$. 
Note that $H$ is a $p$-random subgraph of $G$ and,
if $C$ is the only cycle in $H$, then $C$ is necessarily the first 
cycle encountered in the ordering.

\section*{Statement of AI use}
I used Claude to rephrase the results in~\cite{CCZ} in the general form presented in Theorem~\ref{new}.
The proof presented here is mine, but it builds on the ideas in~\cite{CCZ} and in Claude's summary of that paper.

\section*{Acknowledgement} I thank Rutger Campbell for useful discussions.


\begin{thebibliography}{77}

\bibitem{CCZ} K. Chandrasekaran, C. Chekuri, W. Zhu, Random deletion for circuits in regular matroids,
arXiv:2610.33918 (Oct 2026)

\bibitem{Karger}
D.R. Karger, Global min-cuts in RNC, and other ramifications of a simple min-cut algorithm.
In Proceedings of the Fourth Annual ACM-SIAM Symposium on Discrete Algorithms (SODA),
pages 21–30. SIAM, 1993.

\bibitem{Subramanian}
A. Subramanian, A polynomial bound on the number of light cycles in an undirected graph.
Information Processing Letters, 53(4):173–176, 1995.

\end{thebibliography}
\end{document}